\documentclass{amsart}

\usepackage{amssymb,amsfonts}
\usepackage[all,arc]{xy}
\usepackage{enumerate}
\usepackage{mathrsfs}
\usepackage{tikz-cd}
\usepackage{upgreek}
\usepackage{appendix}
\usepackage{graphicx}
\usepackage{amscd}
\usepackage{tikz}
\usepackage{amsmath}
\usepackage{amsthm}
\usepackage[normalem]{ulem}
\usetikzlibrary{
  arrows.meta,decorations.markings,
  positioning,
  calc,
  decorations.pathreplacing
}

\usepackage{hyperref}  
\hypersetup{%
  bookmarksnumbered=true,%
  colorlinks=true,%
  linkcolor=blue,%
  citecolor=blue,%
  filecolor=blue,%
  menucolor=blue,%
  urlcolor=blue,%
  pdfnewwindow=true,%
  pdfstartview=FitBH}

\def\makeautorefname#1#2{\expandafter\def\csname#1autorefname\endcsname{#2}}

\makeautorefname{equation}{Equation}
\def\equationautorefname~#1\null{(#1)\null}
\makeautorefname{footnote}{footnote}%
\makeautorefname{item}{item}%
\makeautorefname{figure}{Figure}%
\makeautorefname{table}{Table}%
\makeautorefname{part}{Part}%
\makeautorefname{appendix}{Appendix}%
\makeautorefname{chapter}{Chapter}%
\makeautorefname{section}{Section}%
\makeautorefname{subsection}{Section}%
\makeautorefname{subsubsection}{Section}%
\makeautorefname{theorem}{Theorem}%
\makeautorefname{thm}{Theorem}%
\makeautorefname{sta}{Statement}%
\makeautorefname{cor}{Corollary}%
\makeautorefname{lem}{Lemma}%
\makeautorefname{prop}{Proposition}%
\makeautorefname{pro}{Property}
\makeautorefname{conj}{Conjecture}%
\makeautorefname{conj}{Convention}%
\makeautorefname{defn}{Definition}%
\makeautorefname{notn}{Notation}
\makeautorefname{notns}{Notations}
\makeautorefname{rem}{Remark}%
\makeautorefname{rems}{Remarks}%
\makeautorefname{quest}{Question}%
\makeautorefname{exmp}{Example}%
\makeautorefname{ax}{Axiom}%
\makeautorefname{claim}{Claim}%
\makeautorefname{ass}{Assumption}%
\makeautorefname{asses}{Assumptions}%
\makeautorefname{con}{Construction}%
\makeautorefname{prob}{Problem}%
\makeautorefname{warn}{Warning}%
\makeautorefname{obs}{Observation}%
\newcommand{\R}{\mathbb R}
\newcommand{\Hess}{\operatorname{Hess}}
\newcommand{\Crit}{\operatorname{Crit}}
\newcommand{\Fix}{\operatorname{Fix}}

\newtheorem{thm}{Theorem}[section]

\newtheorem{prop}{Proposition}[section]
\newtheorem{lem}{Lemma}[section]

\newtheorem{conj}{Conjecture}[section]

\theoremstyle{definition}

\newtheorem{rem}{Remark}[section]

\makeatletter
\let\c@obs=\c@thm
\let\c@cor=\c@thm
\let\c@prop=\c@thm
\let\c@lem=\c@thm
\let\c@prob=\c@thm
\let\c@con=\c@thm
\let\c@conj=\c@thm
\let\c@defn=\c@thm
\let\c@notn=\c@thm
\let\c@notns=\c@thm
\let\c@exmp=\c@thm
\let\c@ax=\c@thm
\let\c@pro=\c@thm
\let\c@ass=\c@thm
\let\c@warn=\c@thm
\let\c@rem=\c@thm
\let\c@conv=\c@thm
\let\c@sch=\c@thm
\numberwithin{equation}{section}
\makeatother

\title[Ivrii's conjecture for outer symplectic billiards]{Ivrii's conjecture for three-periodic outer symplectic billiards}
\author{Shuaipeng Liu}
\address{Institut f\"ur Mathematics,Universit\"at Augsburg, 86159 Augsburg, Germany}
\email{E-mail: shuaipeng.liu@uni-a.de}
\thanks{Supported by the China Scholarship Council (No.~201904910808).}

\author{Qinglong Zhou}
\address{Department of Mathematics, Zhejiang University, Hangzhou 310058, Zhejiang, China}
\address{Institut f\"ur Mathematics,Universit\"at Augsburg, 86159 Augsburg, Germany}
\email{E-mail: zhouqinglong@zju.edu.cn}
\thanks{Partially supported by National Natural Science Foundation of China (No.12171426), the Natural Science Foundation of Zhejiang Province (No. LY19A010020) and the China Scholarship Council (No.~202506320326).}

\date{}
\begin{document}
\begin{abstract}
We obtain a Hausdorff dimension estimate for the set of three-periodic points of the outer symplectic billiard associated with a smooth strictly convex closed hypersurface in $\mathbb R^{2d}$, which then shows that this set has zero symplectic measure. This gives an affirmative answer, in every even dimension, to the open problem posed in \cite[p.~19]{OpenProblems26} concerning Ivrii's conjecture for three-periodic multidimensional outer symplectic billiards.
The proof uses the midpoint variational formulation and a sharp bound on the nullity of its constrained Hessian. The sphere realizes both the nullity bound and the resulting Hausdorff dimension bound.
\end{abstract}
\maketitle

\section{Introduction}
The Ivrii's Conjecture is among the central open problems in the theory of billiards \cite{Gut12}. 
It is motivated by the long-standing Weyl conjecture on the second-order asymptotics of the spectrum of the Laplacian in a bounded planar domain $\Omega\in\R^2$
with Dirichlet boundary conditions and smooth boundary, proposed in \cite{Weyl11}. 
Weyl conjectured that the number $N(L)$ of Laplacian eigenvalues of absolute value at most $L$ is
\[
N(L)=\frac{{\rm Area\;}\Omega}{4\pi}L-\frac{{\rm Length\;}\partial\Omega}{4\pi}\sqrt{L}+o(\sqrt{L}),
\qquad L\to\infty.
\]
See \cite[Section 3.3]{LMP23} for an introduction to the topic. 
Ivrii in \cite{Ivrii80} proved that if the set of
periodic points for the billiard in $\Omega$ has measure $0$, then the Weyl conjecture holds for $\Omega$. 
Whether this dynamical condition holds for every smooth Euclidean billiard remains a fundamental question.
\begin{conj}
[Ivrii,1980] The set of periodic billiard orbits in a domain with
a smooth boundary (not necessarily convex) has measure zero.
\end{conj}
Concretely, for a billiard map $T$ with invariant measure $\lambda$, the conjecture takes the form
\[
\lambda\!\left(\bigcup_{n\geq1}\Fix(T^n)\right)=0.
\]
By countable subadditivity, this is equivalent to $\lambda(\Fix(T^n))=0$ for every fixed period $n$. 
The weaker assertion that each $\Fix(T^n)$ has an empty interior excludes open families of periodic points but does not, by itself, imply measure zero. 

For Birkhoff billiards, the period two case is elementary. Rychlik \cite{Rychlik89} proved the period three measure-zero theorem in the plane; Stojanov \cite{Stojanov91} simplified the proof, and Wojtkowski \cite{Wojtkowski94} provided a proof using Jacobi fields. Vorobets \cite{Vorobets94} established the period three conclusion in arbitrary dimensions. Glutsyuk and Kudryashov \cite{GK12} proved that the set of four-periodic points of any planar billiard with piecewise $C^4$ boundary has measure zero. The full conjecture remains open for arbitrary smooth Euclidean domains, including the general planar period five case. For a different class of boundaries, Weinreich \cite[Theorem 1.5]{Weinreich25} proved the all-periodic measure-zero conclusion for bounded components cut out by very general real algebraic plane curves.

Related measure-zero questions arise for other billiard models with specified phase spaces and invariant measures. For planar outer billiards, Genin and Tabachnikov \cite[Theorem~5.3]{GT07} proved that the set of three-periodic points has empty interior and noted that it has measure zero. 
Tumanov and Zharnitsky~\cite{TZ06} considered piecewise smooth convex tables, in which they proved that the set of four-periodic points has an empty interior, provided that no four corners of the boundary form a parallelogram. Tumanov \cite{Tumanov20} then obtained further results on periods five and six under specific constraints. 
For smooth strongly convex tables, Sharipova \cite{Sharipova25} proved that the sets of periodic orbits with certain winding numbers have empty interiors, where the sets of periods three and four particularly have measure zero.
There is another type of planar outer billiards, which is called outer length billiards. Recently, Bialy and Tabachnikov \cite[Theorem 1]{BT26} proved that the sets of period three and four outer length billiards have empty interiors.

For a billiard table with boundary $M$, Albers and Tabachnikov \cite{AT18} define the symplectic billiard map on an open subset of $M\times M$, which they call the positive part of the phase space. For this model, Sharipova \cite[Theorem~1.3]{Sharipova25} proved that the three- and four-periodic point sets have empty interiors in every even dimension under strong convexity.

Outer symplectic billiards provide a higher-dimensional version of the planar outer billiards studied in \cite{Tab95,Tab03,ACT24}, which is also known as multidimensional dual billiards. 
In this setting, the characteristic line of a hypersurface replaces the tangent line of a plane curve, and the reflection in the tangent point defines the exterior billiard map. The open-problem collection \cite[p.~19]{OpenProblems26} explicitly asks whether the three-periodic points of multidimensional outer symplectic billiards associated with a strictly convex closed hypersurface have zero symplectic volume. The main result of this paper provides an affirmative answer to this question for smooth hypersurfaces in every even dimension. More precisely, we prove that the set of three-periodic points has Hausdorff dimension at most $2d-1$ in the $2d$-dimensional exterior phase space, and hence has zero symplectic volume. The estimate is sharp, as shown by the sphere example.

Let $(V,\omega)$ be a linear symplectic space of dimension $2d$, where $d\geq1$, and let $K\subset V$ be a compact, strictly convex body with a smooth boundary $M$. A smooth bundle automorphism $J:TV\to TV$ satisfying that $J^2=-\mathrm{Id}$ is called an almost complex structure. Moreover, it is called $\omega$-compatible if it uniquely determines an inner product $\langle \cdot, \cdot \rangle$ by 
\[
\omega(u,v)=\langle Ju,v\rangle.
\]
In fact, here we fix $J$ as a linear map on $TV$ since $V$ can be identified with the Euclidean space $R^{2d}$. Let $q\in M$ and write $\nu(q)$ the outward unit normal vector at $q$. For each exterior point $z\in V\setminus K$, the strict convexity ensures that $z$ has a unique representation $z=q-tJ\nu(q)$ with $(q,t)\in M\times(0,\infty)$, see~\cite{Tab95,Tab03}. We define the outer symplectic billiard map $T:V\setminus K \to V\setminus K$ by the reflection with respect to the tangent point $q$, that is, 
\begin{equation}\label{eq:map}
z=q-tJ\nu(q) \mapsto Tz= q+ tJ\nu(q), \qquad t>0.
\end{equation}
Indeed, this is the characteristic line through an outer point of a hypersurface in a symplectic vector space, which generalizes the role of the tangent line to a plane curve as the boundary of a symplectic billiard. 
Denote the set of exterior initial points for three-periodic orbits as
\[
P_3=\{z\in V\setminus K:T^3z=z\}.
\]
Let $\mu$ be the symplectic measure induced by the symplectic volume form $\frac{\omega^d}{d!}$.

\begin{thm}\label{thm:main}
Let $M$ be a smooth, strictly convex closed hypersurface as the boundary of a compact subset $K$ in the linear symplectic space $(V,\omega)$ of dimension $2d$. Then the Hausdorff dimension of $P_3$ is bounded above by $2d-1$, and $P_3$ has measure zero in the phase space.
\end{thm}

For the case $d=1$, it descends to the ordinary planar outer billiard ~\cite{GT07}. We now focus on the case $d\geq 2$.
The main step is to show that the kernel of the action Hessian at an oriented critical triangle has dimension at most $2d-1$.
We prove this by showing that a vector in the kernel is determined by its component at any one midpoint. Indeed, if that component vanishes, convexity and the positive symplectic area of the triangle give opposite inequalities for a symplectic pairing. Combining these inequalities with the kernel equations shows that the other two components must also vanish. Only nonnegativity of the second fundamental form is used, so the argument remains valid when some principal curvatures vanish. The implicit function theorem then places the oriented critical locus in a countable union of smooth submanifolds of dimension at most $2d-1$. 
Applying the midpoint reconstruction gives the corresponding covering of $P_3$, and hence the Hausdorff dimension and measure conclusions. For the unit sphere $M=S^{2d-1}$, one has $P_3$ as the sphere of radius 2, so the Hausdorff dimension bound is sharp.

Section~\ref{sec:variational} gives the variational description of the midpoints and the positivity of the symplectic area of an oriented critical triangle based on the second fundamental form. Section~\ref{sec:hessian} computes the constrained Hessian and provides the boundary control of its kernel. Section~\ref{sec:measure} establishes the dimension and measure conclusions for the set of period three orbits. Section~\ref{sec:sharp} treats the sharpness in the dimension estimate.

\section*{Acknowledgment}
The authors used ChatGPT 6 to assist in revising the language and checking parts of the computations. They also used it to identify potentially relevant literature and locate original sources. The authors take full responsibility for the mathematical content, the accuracy of the citations, and the final text of the paper.

\section{Midpoint variational formulation and convexity}\label{sec:variational}

Let $(V,\omega)$ be a linear symplectic space of dimension $2d$ with $d\geq 1$. Let $K\subset V$ be a compact and strictly convex subspace with smooth boundary $M$. Denote by $(TM)^{\omega}=\operatorname{ker}\omega(TM, \cdot)$ the characteristic distribution of $M$, that is,
\[
(T_q M)^\omega=\{v\in T_q V:\, \omega(u,v)=0,\ \forall u\in T_q M \},\qquad  q\in M.
\]
Take an $\omega$-compatible almost complex structure $J:TV\to TV$ with $J^2= -\mathrm{Id}$. It uniquely determines a Euclidean inner product $\langle \cdot, \cdot \rangle$ on $TV$ by
\[
\omega(u,v)=\langle Ju,v \rangle.
\]
Write $\nu(q)$ the outward unit normal vector at $q$. Then the characteristic line at $q\in M$ is $(T_qM)^\omega=\mathbb R J\nu(q)$. Indeed, for $u\in T_qM$, we have 
\[
\omega(J\nu(q),u)= \langle J\circ J\nu(q), u\rangle =-\langle\nu(q),u\rangle=0.
\]

We now consider the function whose critical points correspond to periodic trajectories.
For Birkhoff billiards, this function is the perimeter length of inscribed polygons, whereas 
for outer symplectic billiards, it is the symplectic area counted with certain multiplicities.

Let $n$ be an odd number and $(z_1,\ldots,z_n)$
an $n$-tuple of points in space $V$. 
Set $q_i=(z_i+z_{i+1})/2$ where the index $i=1,\ldots,n$ is understood cyclically. We denote by $M^n=M\times M \times \cdots \times M$. The following result is contained in \cite{Tab95,Tab03}.

\begin{lem}[\cite{Tab03}, Lemma 2.1]
The points $(z_1,\ldots,z_n)$ form an $n$-periodic orbit of the outer symplctic billiard relation with respect to $M$ if and only if the points $q_1,\ldots,q_n$ lie on $M$ and the n-tuple $(q_1,\ldots,q_n)$ is a critical point of the function on $M^{n}$ given by the formula
\[
F(q_1,\ldots,q_n) = \sum_{1\le i<j\le n}(-1)^{i+j}\omega(q_i,q_j).
\]
\end{lem}
For $n=3$, $F$ is negative twice the symplectic area of a triangle inscribed in the dual billiard hypersurface $M$ as
\begin{equation}\label{eq:action}
F(q_1,q_2,q_3)=-\omega(q_1,q_2)-\omega(q_2,q_3)-\omega(q_3,q_1).
\end{equation}
For convenience, we regard $F$ as a function defined on $V^{3}$ and write $f=F|_{M^3}$.

Suppose $z_1,z_2,z_3$ form a three-periodic orbit, with $Tz_i=z_{i+1}$.  Then $z_1,z_2,z_3$ can be represented by their midpoints $q_i=(z_i+z_{i+1})/2$ as
\begin{equation}\label{eq:inverse}
z_1=q_1-q_2+q_3,\quad z_2=q_1+q_2-q_3,\quad z_3=-q_1+q_2+q_3.
\end{equation}
For a triple $q=(q_1,q_2,q_3)^T\in M^{3}$, put
\begin{equation}\label{eq:edges}
e_1=q_3-q_2,\qquad e_2=q_1-q_3,\qquad e_3=q_2-q_1.
\end{equation}
Thus, $e_1+e_2+e_3=0$ and we have
\begin{equation}\label{z_i.diff}
z_{i+1}-z_i=-2e_i,
\end{equation}
for $1\le i\le3$.
Differentiation of~\eqref{eq:action} in each factor gives
\begin{equation}\label{eq:first}
d_iF(u_i)=\omega(u_i,e_i),\qquad u_i\in T_{q_i}M.
\end{equation}
Consequently, $q=(q_1,q_2,q_3)$ is critical precisely when each $e_i$ belongs to the characteristic line at $q_i$. Thus, we have
\[
\operatorname{Crit}(f)=\{q\in M^3:e_i=-r_iJ\nu(q_i)\text{ for some }r_i\in\R,\ i=1,2,3\}.
\]
We then define the oriented critical locus of $f$ by
\begin{equation}\label{eq:C}
\mathcal C:=\{q\in M^3:e_i=-r_iJ\nu(q_i)\text{ for some }r_i>0,\ i=1,2,3\} \subset \operatorname{Crit}(f).
\end{equation}
In particular, all three points of a triple in $\mathcal C$ are distinct. Define the map $Z\colon V^{3}\to V$ by
\begin{equation}\label{eq:reconstruction}
Z(q_1,q_2,q_3)=q_1-q_2+q_3,
\end{equation}
which reconstructs the initial vertex of a three-periodic outer symplectic billiard trajectory from its three consecutive midpoints.
Although \(Z\) is defined on all of \(M^3\), only triples satisfying the equation in ~\eqref{eq:C} for the characteristic line with $r_i>0$ reconstruct genuine billiard trajectories. 
In fact, the role of \(Z\) is to transfer the dimension estimate for such critical triples to the set of three-periodic points in the exterior phase space.
We present the following statement to relate the three-periodic orbits and the critical locus $\mathcal C$.

\begin{prop}\label{prop:encoding}
The image of the oriented critical locus under the map $Z$ corresponds to the set of initial points of three-periodic orbits, that is, $P_3=Z(\mathcal C)$.
\end{prop}
\begin{proof}
For any $z_1\in P_3$,
$\{z_1,Tz_1,T^2z_1\}$ is a three-periodic orbit. 
Write $z_2=Tz_1,\;z_3=T^2z_1$ and $q_i=(z_i+z_{i+1})/2$ for $i=1,2,3$.
Then by~\eqref{eq:map}, we have
\[
z_{i+1}-z_i=Tz_i-z_i=2t_iJ\nu(q_i),
\]
for some $t_i>0$.
Together with \eqref{z_i.diff}, we obtain $e_i=-t_iJ\nu(q_i)$.
It follows that $q\in\mathcal C$ and $z_1=Z(q)$, and hence $P_3 \subset Z(\mathcal C)$.

Conversely, for $q=(q_1,q_2,q_3)\in\mathcal C$ define $z_i$ by~\eqref{eq:inverse}. Then
\[
z_i=q_i-r_iJ\nu(q_i),\qquad z_{i+1}=q_i+r_iJ\nu(q_i).
\]
Both points lie in the supporting hyperplane at $q_i$ and differ from $q_i$. Strict convexity implies that this supporting hyperplane meets $K$ only at $q_i$, so both are exterior points. Equation~\eqref{eq:map} gives $Tz_i=z_{i+1}$ and it therefore implies that $Z(\mathcal C) \subset P_3$. This proves the asserted equality.
\end{proof}

At a point $q_i\in M$, we define the second fundamental form by
\begin{equation}\label{Bi}
B_i(u,v)=\langle D\nu(q_i)u,v\rangle, \qquad u,v\in T_{q_i}M,
\end{equation}
where $\nu(q_i)$ is the outward unit normal field at $q_i$. It is a standard result that the second fundamental form is symmetric since the ambient Levi-Civita connection is torsion-free. Moreover, this form $B_i$ is positive semidefinite due to the strict convexity of the domain $K$. To see that, let $\gamma$ be a boundary curve through $q_i$ with initial velocity $u$. The supporting-hyperplane inequality gives
\begin{equation}\label{supporting ineq}
\langle\nu(q_i),\gamma(t)-q_i\rangle\leq0,
\end{equation}
and its second derivative at zero is nonpositive. Differentiating $\langle\nu(\gamma(t)),\gamma'(t)\rangle=0$ shows that this derivative is $-B_i(u,u)$, proving $B_i(u,u)\geq0$.

\begin{rem}\label{rem:convexity}
In fact, the planar outer billiard results in \cite{Sharipova25} assume strong convexity, which states that the second fundamental form is positive definite at every boundary point. Instead, we assume the strict convexity specified above. We will show in section 3 that the Hessian argument requires only positive semidefiniteness of the second fundamental form.
\end{rem}

\begin{lem}\label{lem:area}
For every $q\in\mathcal C$, we have
\begin{equation}\label{eq:area}
\omega(e_1,e_2)>0.
\end{equation}
In particular, $W:=\operatorname{span}\{e_1,e_2\}$ is a symplectic plane, and
\begin{equation}\label{eq:tangents}
T_{q_i}M=e_i^\omega=\R e_i\oplus W^\omega\qquad(i=1,2,3).
\end{equation}
\end{lem}
\begin{proof}
The expressions $e_1=-r_1J\nu(q_1)$ from \eqref{eq:C} and $e_2=q_1-q_3$ from \eqref{eq:edges} imply that
\[
\omega(e_1,e_2)=\omega(-r_1J\nu(q_1),q_1-q_3)
=r_1\langle\nu(q_1),q_1-q_3\rangle>0,
\]
where the last strict inequality follows from $q_3\ne q_1$ and strict convexity. The decomposition of the tangent space $T_{q_i}M$ follows from the characteristic line condition and the natural symplectic splitting $V=W\oplus W^\omega$. Within $W$, the symplectic orthogonal of a nonzero vector $e_i$ is its own span since $\omega(e_1,e_2)>0$.
\end{proof}

\section{The constrained Hessian}\label{sec:hessian}
At a critical point, the Hessian of a function on a manifold is an intrinsically defined symmetric bilinear form on the tangent space. At an oriented critical triangle $q=(q_1,q_2,q_3)$, we decompose the Hessian of $f=F|_{M^3}$ into the restriction of the ambient Hessian to $T_q(M^3)$ and the contribution of the acceleration terms. We use this decomposition to show that the projection from $\ker\Hess_q f$ to $T_{q_i}M$ is injective for each $i=1,2,3$.

\begin{lem}\label{lem:hessian}
At $q\in\mathcal C$, the Hessian $H=\Hess_q f$ is
\begin{equation}\label{eq:H}
H=H_0+(r_1B_1)\oplus (r_2B_2)\oplus (r_3B_3),
\end{equation}
where $r_i>0$ is determined in ~\eqref{eq:C}, $B_i$ is the second fundamental form by ~\eqref{Bi}, and
\begin{equation}
\begin{split}\label{eq:H0}
H_0(u,v)={}&-\omega(u_1,v_2)-\omega(v_1,u_2)
 +\omega(u_1,v_3)+\omega(v_1,u_3)\\
&-\omega(u_2,v_3)-\omega(v_2,u_3), \qquad u,v\in T_qM^3.
\end{split}
\end{equation}
\end{lem}
\begin{proof}
Fix $q=(q_1,q_2,q_3)\in\mathcal C$. We first distinguish the Hessian of the ambient function $F:V^3\to\R$ from that of its restriction $f=F|_{M^3}$. Since $F$ is quadratic, its ambient Hessian is the constant symmetric bilinear form
\[
D^2F_q(u,v) = \left.\frac{\partial^2}{\partial s\,\partial t} F(q+su+tv)\right|_{s=t=0} = H_0(u,v).
\]
Then~\eqref{eq:H0} follows by expanding $F(q+su+tv)$ using the bilinearity of $\omega$ and collecting the terms proportional to $st$. In particular,
\[
D^2F_q(u,u) =-2\omega(u_1,u_2)-2\omega(u_2,u_3)-2\omega(u_3,u_1).
\]
Indeed, this ambient Hessian does not capture the full intrinsic Hessian of $f$ since a curve constrained to $M^3$ generally has a nonvanishing normal acceleration term, which contributes because the ambient differential $DF_q$ does not have to vanish.

Indeed, equation~\eqref{eq:first}, which also holds for arbitrary ambient vectors $u_i\in V$, gives
\[
\langle\nabla_iF,u_i\rangle =\omega(u_i,e_i) =\langle u_i,-Je_i\rangle.
\]
Using $e_i=-r_iJ\nu(q_i)$ and $J^2=-I$, we obtain
\[
\nabla_iF=-Je_i=-r_i\nu(q_i).
\]
Thus, each ambient gradient is normal to $M$, and its restriction to $T_{q_i}M$ vanishes.

Let $u=(u_1,u_2,u_3)\in T_q(M^3)$ and choose an arbitrary smooth curve $q(t)=(q_1(t),q_2(t),q_3(t)) \in M^3$ with $q_i(0)=q_i$ and $q_i'(0)=u_i$ for $i=1,2,3$. At the critical point $q$, the second derivative along such a curve depends only on its initial velocity, so
\begin{equation}\label{Hess.f}
\Hess_q f(u,u) =\left.\frac{d^2}{dt^2}f(q(t))\right|_{t=0} =D^2F_q(u,u)+\sum_{i=1}^3 \langle\nabla_iF,q_i''(0)\rangle.
\end{equation}
To compute the acceleration terms $\langle \nabla_iF(q),\gamma_i''(0)\rangle$ in \eqref{Hess.f}, differentiating the orthogonality relation
$\langle \nu(q_i(t)),q_i'(t)\rangle=0$ at $t=0$ yields
\[
0=\langle D\nu(q_i)u_i,u_i\rangle +\langle\nu(q_i),q_i''(0)\rangle =B_i(u_i,u_i)+\langle\nu(q_i),q_i''(0)\rangle.
\]
Consequently,
\[
\langle\nabla_iF,q_i''(0)\rangle
=-r_i\langle\nu(q_i),q_i''(0)\rangle
=r_iB_i(u_i,u_i),
\]
and therefore
\[
\Hess_q f(u,u)=H_0(u,u)+\sum_{i=1}^3r_iB_i(u_i,u_i).
\]
Since both sides arise from symmetric bilinear forms, the polarization identity
\[
H(u,v)=\frac12\bigl(H(u+v,u+v)-H(u,u)-H(v,v)\bigr)
\]
implies that
\[
\Hess_q f(u,v)=H_0(u,v)+\sum_{i=1}^3r_iB_i(u_i,v_i).
\]
In terms of the second fundamental forms $B_i$, the contribution of the acceleration terms is the direct sum $\bigoplus_{i=1}^3(r_i B_i)$. This gives~\eqref{eq:H}. Finally, $r_iB_i\ge0$ immediately follows from \eqref{eq:C} and \eqref{Bi}.
\end{proof}

Subsequently, the following proposition provides an upper bound on the dimension of the kernel of the constrained Hessian $\Hess_qf$, which plays a central role in proving the dimension estimate of the critical locus $\mathcal C$.

\begin{prop}\label{prop:kernel}
For every $q\in\mathcal C$ and every $i\in\{1,2,3\}$, projection onto the $i$th factor restricts to an injective linear map
\[
\ker\Hess_qf\longrightarrow T_{q_i}M.
\]
Consequently,
\begin{equation}\label{eq:nullity}
\dim\ker\Hess_qf\leq2d-1.
\end{equation}
\end{prop}

\begin{proof}
By cyclic symmetry, we just need to prove for $i=1$. Define the linear projection
\[
\pi_1:T_q(M^3)\longrightarrow T_{q_1}M,\qquad
\pi_1(u_1,u_2,u_3)=u_1.
\]
Since $\ker H$ is a vector space,
to prove that $\pi_1|_{\ker H}$ is injective, it suffices to show that, for $u=(u_1,u_2,u_3)\in\ker H$, the condition $u_1=0$ implies $u=0$.

Let $u=(u_1,u_2,u_3)\in\ker H$. Taking $v=(v_1,0,0)$, $v=(0,v_2,0)$ and $v=(0,0,v_3)$
in $H(u,v)=0$ gives, respectively,
\begin{align}
r_1B_1(u_1,v_1)+\omega(v_1,u_3-u_2)&=0,\label{eq:k1}\\
r_2B_2(u_2,v_2)+\omega(v_2,u_1-u_3)&=0,\label{eq:k2}\\
r_3B_3(u_3,v_3)+\omega(v_3,u_2-u_1)&=0,\label{eq:k3}
\end{align}
where each $v_i\in T_{q_i}M$ is arbitrary.

Now suppose $u_1=0$. Equation~\eqref{eq:k1} and the characteristic-line identity imply
\begin{equation}\label{eq:alpha}
u_3-u_2=\alpha e_1
\end{equation}
for some $\alpha\in\R$. Taking $v_2=u_2$ in~\eqref{eq:k2} and $v_3=u_3$ in~\eqref{eq:k3} yields
\begin{equation}\label{eq:nonnegative}
s:=\omega(u_2,u_3)=r_2B_2(u_2,u_2)=r_3B_3(u_3,u_3)\geq0.
\end{equation}
On the other hand, it follows from \eqref{eq:tangents} that $u_i\in T_{q_i}M=e_i^{\omega}$ for $i=2,3$, which gives
 $\omega(u_2,e_2)=\omega(u_3,e_3)=0$. Substituting~\eqref{eq:alpha} and $e_3=-e_1-e_2$ 
 into the equality $\omega(u_3,e_3)=0$ gives
\[
0=\omega(u_2+\alpha e_1,-e_1-e_2) =-\omega(u_2,e_1)-\alpha \omega(e_1,e_2).
\]
It follows that
\begin{equation}\label{eq:negative}
s=\omega(u_2,u_2+\alpha e_1)=\alpha\omega(u_2,e_1)=-\alpha^2\omega(e_1,e_2).
\end{equation}
Since $\omega(e_1,e_2)>0$ by Lemma~\ref{lem:area}, equations~\eqref{eq:nonnegative}--\eqref{eq:negative} imply $\alpha=0$ and $s=0$. Thus, $u_2=u_3=:w$.
Therefore, together with $r_2,r_3>0$,
we obtain
\[
B_2(w,w)=B_3(w,w)=0.
\]

For a positive semidefinite symmetric form $B$, the identity $B(w,w)=0$ implies $B(w,v)=0$ for every $v$. Indeed, we fix $v$ and use the symmetry, the semidefiniteness and the bilinearity of $B$. It follows that
\[
0\leq B(w+tv,w+tv)=2tB(w,v)+t^2B(v,v), \qquad\forall t\in\R.
\]
For $t>0$, division by $t$ and passage to the limit $t\downarrow0$ give $B(w,v)\geq0$. 
For $t<0$, division reverses the inequality, and passage to the limit $t\uparrow0$ gives $B(w,v)\leq0$. Thus, $B(w,v)=0$. 
Now, by applying the above property to the bilinear forms $B_2$ and $B_3$, we have
$B_2(w,\cdot)=B_3(w,\cdot)=0$. 
Equations~\eqref{eq:k2}--\eqref{eq:k3} then imply
\[
w\in(T_{q_2}M)^\omega\cap(T_{q_3}M)^\omega =\R e_2\cap\R e_3=\{0\},
\]
since $\omega(e_2,e_3)=\omega(e_1,e_2)\ne0$. Consequently, we obtain that $u=(u_1,u_2,u_3)=0$. This proves the injectivity of $\pi_1|_{\ker H}$ and therefore the dimension estimate.
\end{proof}

The proof uses positive semidefiniteness of the second fundamental forms to obtain the inequality in~\eqref{eq:nonnegative} and to deduce $B_i(w,\cdot)=0$ from $B_i(w,w)=0$. Thus, the nullity bound~\eqref{eq:nullity} allows vanishing principal curvatures, as discussed in Remark~\ref{rem:convexity}.

The following complementary calculation describes the ambient Hessian that is independent of the curvature. Write the inertia of a symmetric form as $(n_+,n_-,n_0)$.

\begin{prop}\label{prop:inertia}
At every $q\in\mathcal C$, the form $H_0$ has inertia
\[
(n_+(H_0),n_-(H_0),n_0(H_0))=(2d,2d-1,2d-2).
\]
\end{prop}
\begin{proof}
The splitting~\eqref{eq:tangents} gives an $H_0$-orthogonal decomposition into the three characteristic lines and $(W^\omega)^3$. On the characteristic part, write $u_i=b_ie_i$. Substituting $e_3=-e_1-e_2$ into equation~\eqref{eq:H0}, we obtain that
\begin{equation}\label{H0.part1}
\begin{split}
H_0(u,u)&=-2\omega(b_1e_1,b_2e_2)-2\omega(b_2e_2,b_3e_3)-2\omega(b_3e_3,b_1e_1)\\
&=-2b_1b_2\omega(e_1,e_2)-2b_2b_3\omega(e_2,-e_1-e_2)-2b_3b_1\omega(-e_1-e_2,e_1)\\
&=-2(b_1b_2+b_2b_3+b_3b_1)\omega(e_1,e_2)\\
&=-2a(b_1b_2+b_2b_3+b_3b_1).
\end{split}
\end{equation}

In the coordinates $(b_1,b_2,b_3)$, equation~\eqref{H0.part1} gives the matrix
\[
[H_0]=
\begin{pmatrix}
0&-a&-a\\
-a&0&-a\\
-a&-a&0
\end{pmatrix}.
\]
The matrix has eigenvalues $-2a,a,a$, and hence inertia $(2,1,0)$.

On $(W^\omega)^3$, use the invertible coordinates
\[
\alpha=u_1-u_2,\qquad\beta=u_3-u_2,\qquad\gamma=u_2.
\]
Direct substitution in \eqref{eq:H0} gives 
\begin{equation}
\begin{split}
H_0(u,u)&=-2\omega(u_1,u_2)-2\omega(u_2,u_3)-2\omega(u_3,u_1)\\
&=-2\omega(u_2+\alpha,u_2)+2\omega(u_1-u_2,u_3)\\
&=-2\omega(\alpha,u_2)+2\omega(\alpha,u_3)\\
&=2\omega(\alpha,u_3-u_2)\\
&=2\omega(\alpha,\beta). 
\end{split}
\end{equation}
Nondegeneracy of $\omega|_{W^\omega}$ shows that its radical consists exactly of the $\gamma$ variables and has dimension $2d-2$. In each Darboux coordinate pair, the remaining quadratic form is
\[
2(\alpha_x\beta_y-\alpha_y\beta_x)=\frac12\Bigl[ (\alpha_x+\beta_y)^2+(\alpha_y-\beta_x)^2-(\alpha_x-\beta_y)^2-(\alpha_y+\beta_x)^2 \Bigr],
\]
which, after an invertible linear change of variables, is a sum of
two positive squares and two negative squares, and hence has inertia
$(2,2,0)$.
Its inertia over all $d-1$ coordinate pairs is $(2d-2,2d-2,0)$. Adding the two contributions proves the claim, including $d=1$, when $W^\omega=\{0\}$.
\end{proof}

\section{From Hessian nullity to phase-space dimension}\label{sec:measure}
Recall that $P_3=\{z\in V\setminus K:T^3z=z\}$ is the set of exterior initial points for three-periodic orbits and $\mu$ is the measure induced by the symplectic volume form $\omega^d/d!$, where $d$ is half of the dimension of $V$. We use $\operatorname{dim_H}$ to denote the Hausdorff dimension. Now we aim to prove the main Theorem~\ref{thm:main}. To be more precise, we prove the following statement.

\begin{thm}\label{main.thm.extended}
The set $P_3$ is contained in a countable union of smooth images of manifolds of dimension at most $2d-1$. In particular,
\[
\dim_{\mathrm H}P_3\leq2d-1,\qquad \mu(P_3)=0.
\]
The dimension estimate is sharp for every $d\geq1$.
\end{thm}

Note that the critical locus is not necessarily a smooth submanifold. Nevertheless, the following lemma exhibits the dimension estimate for the critical locus. Namely, if the Hessian nullity is at most $k$ at the critical points under consideration, then those points can be covered by countably many smooth submanifolds of dimension at most $k$.

\begin{lem}\label{lem:cover}
Let $X$ be a smooth $n$-manifold and $f\in C^\infty(X)$. For any subset $A\subset\Crit(f)$, if there exists $k\geq0$ such that
\begin{equation}\label{dim est}
\dim\ker\Hess_xf\leq k,\qquad \forall x\in A,
\end{equation}
then $A$ is contained in a countable union of embedded smooth submanifolds of dimension at most $k$. Moreover, for every $C^1$-map $G:X\to\R^m$,
\begin{equation}\label{Hausdorff dim G}
\dim_{\mathrm H}G(A)\leq k.
\end{equation}
In particular, $G(A)$ has Lebesgue outer measure zero provided that $k<m$.
\end{lem}

\begin{proof}
Let $A$ be a subset of $\operatorname{Crit}(f)$ and satisfy ~\eqref{dim est} for some integer $k\geq 0$. If $k\geq n$, it suffices to choose a countable atlas of $X$, since $X$ is second countable. Otherwise, suppose that $k<n$ and put $r=n-k>0$. At each $x\in A$, the rank-nullity theorem gives $\operatorname{rank}\Hess_x f\ge n-k=r$, since $\dim\ker\Hess_x f\le k$. We pick an open neighborhood $U_x$ with local coordinates $(y_1,\ldots,y_n)$ around $x$ and write
\[
df=\sum_{i=1}^n h_i\,dy_i,\qquad h_i=\frac{\partial f}{\partial y_i}.
\]
With respect to the Levi-Civita connection of a Riemannian metric on $X$, the Hessian has components
\[
(\Hess f)_{ij}=\frac{\partial h_i}{\partial y_j}-\sum_{\ell=1}^n \Gamma^\ell_{ji}h_\ell,
\]
where $\Gamma^\ell_{ji}$ are the Christoffel symbols. Since $x$ is a critical point of $f$, we have $h_\ell(x)=0$ for every $\ell$. Thus, the matrix of $\Hess_x f$ is
\[
\left(\frac{\partial^2 f}{\partial y_j\,\partial y_i}(x)\right)_{i,j=1}^n = \left(\frac{\partial h_i}{\partial y_j}(x)\right)_{i,j=1}^n,
\]
the Jacobian matrix of $h=(h_1,\ldots,h_n)$ at $x$. We can then choose $r$ linearly independent rows of the differential $Dh(x)$ at $x$. That is, the corresponding components $h_{i_1},\ldots,h_{i_r}$ have linearly independent differentials at $x$. By the implicit function theorem, after shrinking $U_x$, the common zero set
\[
N_x:=\{y\in U_x:h_{i_1}(y)=\cdots=h_{i_r}(y)=0\}
\]
is a smooth embedded submanifold of dimension $n-r=k$. The subspace $A$ is second-countable due to the second countability of $X$. Applying this to the relative open cover $\{A\cap U_x:x\in A\}$, we obtain a family of points $x_1,x_2,\ldots\in A$ such that
\[
A\subset\bigcup_{\ell=1}^{\infty}U_{x_\ell}.
\]
For each $\ell$, every point of $A\cap U_{x_\ell}$ is critical and therefore belongs to $N_{x_\ell}$. Therefore, we conclude that
\[
A\subset\bigcup_{\ell=1}^{\infty}N_{x_\ell}
\]
has a countable covering by embedded smooth submanifolds $\{N_{x_\ell}\}$ of dimension $k$. This proves the countable union assertion.

Now, consider a $C^1$-map $G:X\to \mathbb R^m$. It is locally Lipschitz with respect to the Riemannian distance on $X$. Indeed, by second countability, we can choose a countable open cover $\{U_j\}$ of $X$ such that $G|_{U_j}$ is Lipschitz for each $j$. The dimension estimate for Lipschitz maps \cite[Corollary~2.4(a)]{Falconer03} gives
\[
\dim_{\mathrm H}G(A\cap U_j)\le \dim_{\mathrm H}(A\cap U_j).
\]
Since $G(A)=\bigcup_j G(A\cap U_j)$, the countable stability of the Hausdorff dimension provides
\[
\dim_{\mathrm H}G(A) =\sup_j\dim_{\mathrm H}G(A\cap U_j) \le \dim_{\mathrm H}A \le k.
\]
The first inequality follows from the preceding Lipschitz estimate and the monotonicity of the Hausdorff dimension, since $A\cap U_j\subseteq A$. The last follows from the countable cover of $A$ by smooth submanifolds of dimension at most $k$.

Finally, we have the $m$-dimensional Hausdorff measure $\mathcal H^m(G(A))=0$ since $\dim_{\mathrm H}G(A)\leq k<m$. In fact, the $m$-dimensional Hausdorff measure on $\R^m$ agrees with the Lebesgue outer measure up to a positive constant \cite[Section~2.1]{Falconer03}. Consequently, $G(A)$ has Lebesgue outer measure zero.
\end{proof}

We then prove Theorem~\ref{main.thm.extended}, while we defer the sharpness of the dimension estimate until section 5 by giving an explicit example.

\begin{proof}[Proof of Theorem~\ref{main.thm.extended}]
Consider the smooth manifold $X$ to be $M^3=M\times M \times M$ and the smooth function $f$ to be the restriction $F|_{M^3}$ given by ~\eqref{eq:action}. We prove the theorem by applying Lemma~\ref{lem:cover} for the subset $A=\mathcal C \subset \operatorname{Crit}(f)$ and the $C^1$-map $G$ as the restriction of $Z$ given by ~\eqref{eq:reconstruction}, where we identify the $2d$-dimensional linear symplectic space $V$ with $\mathbb R^{2d}$ using linear Darboux's coordinates. Indeed, the symplectic volume measure is then the standard Lebesgue measure in these coordinates. For each $q\in\mathcal C$, Proposition~\ref{prop:kernel} shows that the projection onto the first factor defines an injective map
\[
\ker\Hess_q f \longrightarrow T_{q_1}M, \qquad (u_1,u_2,u_3)\longmapsto u_1.
\]
It follows that $\dim\ker\Hess_q f\le 2d-1$ for every $q\in\mathcal C$, which means that the nullity hypothesis~\eqref{dim est} holds with $k=2d-1$. Then Lemma~\ref{lem:cover} applies, and the critical locus $\mathcal C$ is contained in a countable union of embedded smooth submanifolds of dimension at most $2d-1<2d$. Since $G(A)=Z(\mathcal C)$ is identified with $P_3$, the set of the exterior initial points for three-periodic orbits, by Proposition~\ref{prop:encoding}, we conclude that
\[
\operatorname{dim_H}P_3 = \dim_{\mathrm H}G(A) \leq k.
\]
Moreover, the symplectic volume measure $\mu(P_3)$ is hence zero.
\end{proof}

\section{Sharpness and the spherical model}\label{sec:sharp}
The upper bounds above are attained by the unit sphere. This example also identifies a geometric source of a maximal Hessian kernel.

\begin{prop}\label{prop:sphere}
For $M=S^{2d-1}$, the set $P_3=Z(\mathcal{C})$ is the sphere of radius $2$. At every oriented critical triple $q\in \mathcal C$ associated with a three-periodic orbit,
\[
\dim\ker\Hess_q f=2d-1.
\]
\end{prop}
\begin{proof}
Put $R=\exp(2\pi J/3)$ as the rotation of $M$ along the characteristic line direction. For every $p\in S^{2d-1}$, each component
\begin{equation}\label{eq:sphere}
q_1=p,\qquad q_2=Rp,\qquad q_3=R^2p
\end{equation}
satisfies $e_i=-\sqrt3Jq_i$ for $i=1,2,3$. 
Therefore, this triple $q=(q_1,q_2,q_3)$ belongs to $\mathcal C$, and its reconstruction is
\[
Z(q)=(I-R+R^2)p=-2Rp,
\]
where $I+R+R^2=0$. As $p$ varies on $M$, the corresponding initial points $Z(q)$ fill the sphere of radius $2$.

On the other hand, there are no other three-periodic points. If $z=q-tJq$ with $|q|=1$, $t>0$, then $|z|^2=1+t^2$ and
\[
Tz=(I+tJ)(I-tJ)^{-1}z = \exp(2\arctan(t)J)z.
\]
The map $T$ is hence a rotation with angle $2\arctan(t)$, which preserves $|z|$ as well as $t$. Since $0<2\arctan(t)<\pi$, the equation $T^3z=z$ forces $2\arctan(t)=2\pi/3$. Thus, $t=\sqrt3$ and $|z|=2$, which show that the initial points of three-periodic orbits must lie in the sphere of radius 2. This proves the sharpness of the dimension estimate.

Finally, the critical points characterized by ~\eqref{eq:sphere} form an embedded $(2d-1)$-dimensional family in $M^3$. Precisely, let $\iota:S^{2d-1}\to M^3$ denote the parametrization $\iota(p)=(p,Rp,R^2p)$ of this family. Since every point of the family is critical, $df_{\iota(p)}=0$ for all $p$. Differentiating this identity in local coordinates gives
\[
\Hess_{\iota(p)}f\bigl(D\iota_p(v),w\bigr)=0,
\]
for every $v\in T_pS^{2d-1}$ and $w\in T_{\iota(p)}(M^3)$.
Thus the tangent space to the family is contained in
$\ker\Hess_{\iota(p)}f$. Since $\iota$ is an embedding,
this tangent space has dimension $2d-1$, and hence
\[
\dim\ker\Hess_{\iota(p)}f\geq 2d-1.
\]
Proposition~\ref{prop:kernel} gives the opposite inequality,
so $\dim\ker\Hess_{\iota(p)}f=2d-1$.
\end{proof}

For the unit sphere, the Hausdorff dimension bound $2d-1$ of $P_3$ is sharp. This completes the proof of Theorem~\ref{main.thm.extended} and hence of Theorem~\ref{thm:main}. The proof controls the dimension of the periodic set through infinitesimal variations of the three midpoints. At an oriented critical triangle, the variations that satisfy the linearized critical point equations form the kernel of the action Hessian. For period three, the relation $e_1+e_2+e_3=0$ and the sign of the symplectic area, together with convexity of the boundary, imply that a variation in this kernel is determined by its component at any one midpoint. This gives the nullity bound $2d-1$. The midpoint approach may also be adapted to period four. For periods larger than or equal to five, the signed-area argument no longer forces the remaining midpoint-variations to vanish when one component is set to zero. We formulate the question below.
\medskip

\noindent\textbf{Question.}
Let $M=\partial K$ be a smooth, strictly convex closed hypersurface in a linear symplectic space $(V,\omega)$ of dimension $2d$, with $d\geq1$, and let $T:V\setminus K\to V\setminus K$ be its outer symplectic billiard map. Is it true that, for every integer $m\geq4$,
\[
\mu\bigl(\Fix(T^m)\bigr)=0?
\]
Here $\mu$ is the symplectic measure and $\Fix(T^m)$ includes points whose least period divides $m$.

\end{document}